\documentclass[11pt]{amsart}
\usepackage{amsmath,amssymb,amsthm,mathtools}
\usepackage[margin=1.1in]{geometry}
\usepackage{graphicx}
\usepackage{booktabs}
\usepackage{enumitem}
\usepackage[hidelinks]{hyperref}

\numberwithin{equation}{section}

\newtheorem{theorem}{Theorem}[section]
\newtheorem{lemma}[theorem]{Lemma}
\newtheorem{proposition}[theorem]{Proposition}
\newtheorem{corollary}[theorem]{Corollary}
\newtheorem*{thmA}{Theorem A}
\newtheorem*{thmAp}{Theorem A$'$}
\newtheorem*{thmB}{Theorem B}

\newtheorem*{exC}{Example C}
\newtheorem*{corD}{Corollary D}

\newtheorem*{thmE}{Theorem E}
\theoremstyle{definition}
\newtheorem{definition}[theorem]{Definition}
\newtheorem{question}[theorem]{Question}
\newtheorem{hypothesis}[theorem]{Hypothesis}
\theoremstyle{remark}
\newtheorem{remark}[theorem]{Remark}
\newtheorem{example}[theorem]{Example}

\DeclareMathOperator{\Spr}{Spr}
\DeclareMathOperator{\WF}{WF}
\DeclareMathOperator{\Ind}{Ind}
\DeclareMathOperator{\Res}{Res}
\DeclareMathOperator{\Irr}{Irr}
\DeclareMathOperator{\Uch}{Uch}
\DeclareMathOperator{\Sat}{Sat}
\newcommand{\sgn}{\mathrm{sgn}}
\newcommand{\Fq}{\mathbb F_q}
\newcommand{\cE}{\mathcal E}
\newcommand{\cF}{\mathcal F}
\newcommand{\cO}{\mathcal O}
\newcommand{\Oreg}{\cO_{\mathrm{reg}}}
\newcommand{\ODpi}{\cO^\vee_{D\pi}}
\newcommand{\g}{\mathfrak g}
\newcommand{\m}{\mathfrak m}
\newcommand{\cc}{\mathfrak c}
\newcommand{\h}{\mathfrak h}
\newcommand{\tG}{\widetilde G}
\newcommand{\tM}{\widetilde M}
\newcommand{\tK}{\widetilde K}
\newcommand{\tC}{\widetilde C}
\newcommand{\tchi}{\widetilde\chi}
\newcommand{\ts}{\widetilde s^*}
\newcommand{\Abar}{\bar A}
\newcommand{\SO}{\mathrm{SO}}
\newcommand{\Sp}{\mathrm{Sp}}
\newcommand{\GL}{\mathrm{GL}}
\newcommand{\Or}{\mathrm{O}}
\newcommand{\St}{\mathrm{St}}

\begin{document}

\title[Endoscopic wavefront sets and Sommers duality]{Endoscopic wavefront sets of finite reductive groups\\ and Sommers duality}

\author{Dan Ciubotaru}
\address{Mathematical Institute, University of Oxford, Oxford OX2 6GG, UK}
\email{dan.ciubotaru@maths.ox.ac.uk}

\author{Ju-Lee Kim}
\address{Department of Mathematics, Massachusetts Institute of Technology, Cambridge, MA 02139, USA}
\email{juleekim@mit.edu}

\date{\today}

\begin{abstract}
Let $G$ be a connected reductive group over $\Fq$, with possibly disconnected centre, with Frobenius $F$, and let $s^*\in G^{*F^*}$ be semisimple. Assume that $p$ is good and $p,q$ are sufficiently large. The wavefront set of a $G^F$-representation $\pi$ in the Lusztig series $\cE(G^F,s^*)$ is the Sommers dual of the pair $(G^*\cdot\mathcal O^\vee_{D_G\pi},s^*)$, where $\mathcal O^\vee_{D_G\pi}$ is the nilpotent parameter of the Alvis--Curtis dual $D_G\pi$.
This can be regarded as a finite-field analogue of the $p$-adic formula obtained by Mason-Brown, Okada, and the first author. 

A similar result holds for the endoscopic wavefront set $\WF(\sigma)$, when $\pi=\pm R^G_M\sigma$ and $M$ is dual to the minimal Levi subgroup containing $C_{G^*}(s^*)$. As a consequence, we see that $\WF(\sigma)$ is the Lusztig--Spaltenstein dual of $M^*\cdot\mathcal O^\vee_{D_G\pi}$ if and only if the class of $s^*$ has trivial image in the canonical quotient of the corresponding complex orbit. In general,  $\WF(\sigma)$ is bounded above by the Lusztig-Spaltenstein dual.
\end{abstract}

\maketitle

\section*{Introduction}

Let $G$ be a connected reductive group over $\Fq$ with Frobenius $F$, let $G^*$ be a dual group, and let $s^*\in G^{*F^*}$ be semisimple. If $\pi$ is a $G^F$-representation, let $\WF(\pi)$ be the wavefront set, in the sense of Kawanaka. Put $C:=C_{G^*}(s^*)$ and $A(s^*):=C/C^\circ$. Let $M^*:=C_{G^*}(Z(C)^\circ)$, the minimal Levi subgroup of $G^*$ containing $C$, and let $M\subseteq G$ be a dual Levi subgroup. Lusztig induction gives a bijection
\[
\cE(M^F,s^*)\xrightarrow{\ \sim\ }\cE(G^F,s^*),\qquad \sigma\mapsto\pi=\pm R^G_M(\sigma)
\]
\cite{L84,BR03,DM20}. We call $\WF(\sigma)$ the \emph{endoscopic wavefront set} of $\pi$. Let $W_s:=W(C^\circ)$. Let $H_s$ be the group with root datum dual to that of $C^\circ$; we call it the \emph{endoscopic group}.

The character $\pi$ determines an $A(s^*)^{F^*}$-orbit of families of $W_s$ (Lemma~\ref{lem:regemb}). From it we define a nilpotent parameter $\cO^\vee_\pi\subseteq\cc=\operatorname{Lie}C^\circ$ up to $C$-conjugacy, normalized so that the Steinberg character corresponds to the principal nilpotent (Definition~\ref{def:param}). Throughout, $p$ is good and $p,q$ are large (Hypothesis~\ref{hyp}).

Our starting point is the following reformulation of Lusztig’s wavefront set formula \cite[\S10.5-10.6, Theorem 11.2]{L92} in terms of Sommers’ generalized duality \cite{Som01}. Results of Sommers and Achar on Lusztig's canonical quotient show that the Lusztig--Spaltenstein dual is always an upper bound for the generalized duality, and determine exactly when the two agree.

\begin{thmA}[Theorem~\ref{thm:main}]
Let $\ODpi$ be the nilpotent parameter of the Alvis--Curtis dual $D_G\pi$. Then
\[
\WF(\pi)=d_S^G\bigl(\Sat^{\g^*}_{\cc}\ODpi,\,s^*\bigr),\qquad
\WF(\sigma)=d_S^M\bigl(\Sat^{\m^*}_{\cc}\ODpi,\,s^*\bigr),
\]
where $d_S$ is Sommers' duality. Here $s^*$ stands for the conjugacy class of its image in the component group of the centralizer of the image of $N$ in $K^*_{\mathrm{ad}}$, for $N\in\ODpi$ and $K\in\{G,M\}$ (Remark~\ref{rem:sommers}).
\end{thmA}

The pair $(s^*,N)$, with $N\in\ODpi$, plays the role of the Langlands parameter of $D_G\pi$. The first formula is a finite-field analogue of the formula $\WF(X)=d(\cO^\vee_{AZ(X)})$ for the algebraic wavefront set in the setting of \cite[Thm.~1.4.1]{CMO-II} (see \S\ref{ss:padic}).

\begin{thmAp}[Proposition~\ref{prop:yes}]
If $C^\circ$ is a Levi subgroup of $G^*$, then $\WF(\sigma)=d_M(\Sat^{\m^*}_{\cc}\ODpi)$ and $\WF(\pi)=d_G(\Sat^{\g^*}_{\cc}\ODpi)$. Here $d_K$ denotes Lusztig--Spaltenstein (Barbasch--Vogan) duality.
\end{thmAp}

If $Z(G)$ is connected, the hypothesis of Theorem~A$'$ is equivalent to $s^*\in Z(M^*)$; in general it is weaker. The hypothesis always holds in type $A$. 

Throughout, we take the image of a component class in Lusztig's canonical quotient after matching the orbit and the class with their complex counterparts as in \S\ref{sec:criterion}. 

\smallskip

The main result of this paper, Theorem B, gives a necessary and sufficient condition for the two formulas in Theorem A to reduce to Lusztig–Spaltenstein duality, and the examples that follow illustrate the role of the canonical quotient in the failure of this equality.

\begin{thmB}[Theorem~\ref{thm:criterion}]
Let $K\in\{G,M\}$, with $\chi=\pi$ or $\chi=\sigma$ respectively. Let $\cO_K:=\Sat^{\mathfrak k^*}_{\cc}\ODpi$, and let $\bar c_K$ be the image of the class of $s^*$ in Lusztig's canonical quotient $\Abar_{K^*_{\mathrm{ad}}}(\cO_K)$. Then
\[
\WF(\chi)\le d_K(\cO_K)
\]
in the closure order, and the following are equivalent:
\begin{enumerate}
\item $\WF(\chi)=d_K(\cO_K)$;
\item $\dim\WF(\chi)=\dim d_K(\cO_K)$;
\item $a_{D_K\chi}=b_{\Spr_K(d_K(\cO_K))}$;
\item $\bar c_K=1$.
\end{enumerate}
These conditions hold for $K=M$ if and only if they hold for $K=G$.
\end{thmB}

Here $q^{a_{D_K\chi}}$ is the $p$-part of the degree of $D_K\chi$, so (3) is a numerical test once $\cO_K$ is known. The orbit $\cO_K$ is not assumed to be special. The inequality is a finite-field analogue of the wavefront upper bound conjecture \cite{CK25}.

\begin{exC}[Propositions~\ref{prop:SO5}, \ref{prop:Sp2n}, \ref{prop:SO7}]\leavevmode
\begin{enumerate}
\item Let $G=\SO_5$, and let $s^*\in\Sp_4$ have eigenspaces two nondegenerate planes. There is $\pi$ with $M=G$ and $\WF(\pi)=(2,2,1)$, a non-special orbit, whereas $d_G(\Sat\ODpi)=(3,1,1)$.
\item Let $G=\Sp_{2n}$ with $n\ge 2$. The characters of degree $(q^n\pm1)/2$ (the Weil characters, Remark~\ref{rem:weil}) in the series of an involution $s^*$ with $C\cong\Or^\pm_{2n}$ have $\WF(\pi)=(2,1^{2n-2})$, which is non-special, whereas $d_G(\Sat\ODpi)=(2,2,1^{2n-4})$.
\item For $G=\SO_7$ there is $\pi$ with $\WF(\pi)=(3,3,1)$, a special orbit, whereas $d_G(\Sat\ODpi)=(5,1,1)$.
\end{enumerate}
\end{exC}

Notice that the property of specialness does not, by itself, detect whether or not the equality with the Lusztig--Spaltenstein duality holds; by Theorem~B, such a criterion involves the class $\bar c_K$ and the orbit dimension.

\begin{corD}[Corollary~\ref{cor:ind}]
$\WF(\pi)=\Ind^{\g}_{\m}\WF(\sigma)$.
\end{corD}

Since induction is not injective, $\WF(\sigma)$ is a finer invariant than $\WF(\pi)$ (Example~\ref{ex:GL5}).

\begin{thmE}[Theorem~\ref{thm:unip}]
Assume Theorems~\ref{thm:L92} and~\ref{thm:KL} for a regular embedding $H_s\hookrightarrow\widetilde H_s$. Let $\tau$ be a unipotent character of $H_s^F$ whose family lies in $\cF(\pi)$. Then $\WF(\tau)=d_{H_s}(\cO^\vee_{D\tau})$. Moreover, $\WF(\sigma)$ (resp.\ $\WF(\pi)$) is the $j$-induction of $\WF(\tau)$ from $\h_s$ to $\m$ (resp.\ $\g$).
\end{thmE}

Theorem~E is a reformulation that separates two steps: duality inside $H_s$, followed by $j$-induction from $W_s$. For the special partitions considered in \cite[Lemma~3.4, Remark~3.6]{AC26}, this $j$-induction agrees with Waldspurger's map (Remark~\ref{rem:wal}).

\subsection*{Notation}
For a connected reductive group $K$ we write $\mathfrak k=\operatorname{Lie}K$. Thus $\g^*$, $\m^*$ and $\cc$ denote the Lie algebras of $G^*$, $M^*$ and $C^\circ$, not linear duals. If $L\subseteq K$ is a closed connected subgroup and $\cO$ is an $L$-orbit in $\mathfrak l$, we write $\Sat^{\mathfrak k}_{\mathfrak l}\cO:=K\cdot\cO$. Since $p$ is good (Hypothesis~\ref{hyp}), the unipotent classes of $K$ and the nilpotent orbits of $\mathfrak k$ have the same parametrization as over $\mathbb C$. This parametrization is compatible with the closure order, with dimensions and with the Springer correspondence \cite{Spa82}; see \cite{CM93} for the classification over $\mathbb C$. We use it to regard wavefront sets and unipotent supports as nilpotent orbits, and we use it only at the level of orbits.

\section{Setting and the question}

Let $G,F,G^*,s^*,C,A(s^*),M^*,M$ be as in the introduction. Since $C\subseteq M^*$, Lusztig induction gives a bijection \cite{L84,BR03}, \cite[Ch.~11]{DM20}
\[
\varepsilon_G\varepsilon_M R^G_M:\cE(M^F,s^*)\xrightarrow{\ \sim\ }\cE(G^F,s^*).
\]
For a connected reductive group $K$ over $\Fq$, $D_K$ denotes Alvis--Curtis duality. For $\chi\in\Irr(K^F)$, we also write $D_K\chi$ for the irreducible character among $\pm D_K\chi$.

\begin{definition}\label{def:endWF}
For $\pi\in\cE(G^F,s^*)$ with $\pi=\pm R^G_M(\sigma)$, the \emph{endoscopic wavefront set} of $\pi$ is
\[
\WF_{\mathrm{end}}(\pi):=\WF(\sigma)\subseteq\m.
\]
\end{definition}

Thus $\WF_{\mathrm{end}}(\pi)$ is a nilpotent orbit in the Lie algebra of the Levi subgroup $M$ attached to the chosen representative $s^*$ of its $G^{*F^*}$-conjugacy class. Replacing $s^*$ by a conjugate replaces $M$ and the orbit by their conjugates.

\begin{question}\label{q:main}
Let $\ODpi$ be as in Definition~\ref{def:param}. Is $\WF(\sigma)=d_M\bigl(\Sat^{\m^*}_{\cc}\ODpi\bigr)$?
\end{question}

Theorem~\ref{thm:criterion} answers Question~\ref{q:main}.

Fix a regular embedding $G\hookrightarrow\tG$ (\S\ref{ss:regemb}) and put $\tM:=M\cdot Z(\tG)$.

\begin{hypothesis}\label{hyp}
The prime $p$ is good for $G$, and $p$ and $q$ are large enough that the main results of \cite{L92} hold for the connected-centre groups $\tG$ and $\tM$ \cite{L92}; see \cite[\S1.3]{Tay16}.
\end{hypothesis}

Hypothesis~\ref{hyp} is assumed in all examples below, in addition to the conditions on $q$ stated there.

\begin{remark}\label{rem:smallp}
The results of \cite{L92} are proved for $p$ and $q$ sufficiently large. Much of this has since been extended. Geck \cite{Gec96} proves the existence of unipotent supports whenever $p$ is good, and Geck and Malle \cite{GM00} remove the restriction on $p$. In good characteristic the unipotent support is given by Lusztig's map, defined by $j$-induction and the Springer correspondence as in Theorem~\ref{thm:L92}; see the introductions of \cite{Tay13,Tay16}. Taylor \cite[Thm.~14.10, Lemma~14.15]{Tay16} proves that, for $p$ good, every irreducible character has a unique wavefront set, equal to the unipotent support of its Alvis--Curtis dual. We retain Hypothesis~\ref{hyp} to apply \cite{L92} directly.
\end{remark}

\begin{remark}[Choice of parabolic]\label{rem:parabolic}
The map $R^G_M$ is defined using a parabolic subgroup $P$ with Levi factor $M$, which need not be $F$-stable; we fix one. The bijection above holds for every choice of $P$ \cite{BR03}. For fixed $s^*$, the nilpotent parameters and geometric wavefront sets depend only on the $A(s^*)^{F^*}$-orbit of families $\cF(\pi)$, and $\cF(\pm R^G_M\sigma)=\cF(\sigma)$ for every $P$ (Lemma~\ref{lem:regemb}(6)). Thus these invariants are independent of the choice of $P$.
\end{remark}

By Lemma~\ref{lem:levi}, there are three cases:
\begin{enumerate}[label=(\roman*)]
\item $C=M^*$, i.e.\ $s^*\in Z(M^*)$;
\item $C\ne M^*$, but $C^\circ$ is a Levi subgroup of $G^*$; then $C$ is disconnected, which requires $Z(G)$ disconnected;
\item $C^\circ$ is not a Levi subgroup of $G^*$.
\end{enumerate}
Question~\ref{q:main} has a positive answer in cases (i) and (ii) (Proposition~\ref{prop:yes}), and can fail in case (iii) (Section~\ref{sec:counter}).

\section{Conventions}

\subsection{Weyl groups and the endoscopic group}
Let $W_s:=W(C^\circ)$. It is a reflection subgroup of $W(M^*)\cong W(M)=:W_M\subseteq W(G)=:W$. A semisimple element of $K$ is \emph{quasi-isolated} if its centralizer lies in no proper Levi subgroup, and \emph{isolated} if the identity component of its centralizer lies in no proper Levi subgroup.

\begin{definition}\label{def:endogroup}
Let $K$ be connected reductive over $\Fq$, and let $t^*\in K^{*F^*}$ be semisimple. The \emph{endoscopic group} attached to $(K,t^*)$ is the connected reductive $\Fq$-group $H$ whose root datum is dual to that of $C_{K^*}(t^*)^\circ$, with the dual Frobenius. Its Weyl group $W(H)=W(C_{K^*}(t^*)^\circ)$ is a reflection subgroup of $W(K)$, well defined up to $W(K)$-conjugacy. Its roots are the coroots of $C_{K^*}(t^*)^\circ$.
\end{definition}

We write $H_s$ for the endoscopic group attached to $(M,s^*)$, or equivalently to $(G,s^*)$, and $\h_s=\operatorname{Lie}H_s$.

\begin{lemma}\label{lem:levi}
Let $M^*_1:=C_{G^*}(Z(C^\circ)^\circ)$.
\begin{enumerate}
\item $Z(C)^\circ=Z(M^*)^\circ$, and $M^*$ is the unique minimal Levi subgroup of $G^*$ containing $C$.
\item $s^*$ is quasi-isolated in $M^*$.
\item The following are equivalent: (a) $C$ is a Levi subgroup of $M^*$; (b) $C=M^*$; (c) $C$ is a Levi subgroup of $G^*$; (d) $s^*\in Z(M^*)$. In this case $C$ is connected.
\item $C^\circ\subseteq M^*_1\subseteq M^*$, and $C^\circ$ is a Levi subgroup of $G^*$ if and only if $C^\circ=M^*_1$. If $C^\circ$ is a Levi subgroup and $C\ne C^\circ$, then $M^*_1\subsetneq M^*$, and $s^*$ is not isolated in $M^*$.
\end{enumerate}
\end{lemma}

\begin{proof}
(1) $M^*$ centralizes $Z(C)^\circ\subseteq C\subseteq M^*$, so $Z(C)^\circ\subseteq Z(M^*)^\circ$. Conversely, $Z(M^*)^\circ$ commutes with $s^*$ and is central in $C\subseteq M^*$, so $Z(M^*)^\circ\subseteq Z(C)^\circ$. If $L\supseteq C$ is a Levi subgroup, then $Z(L)^\circ\subseteq C$ is central in $C$. Hence $Z(L)^\circ\subseteq Z(C)^\circ$, and $L=C_{G^*}(Z(L)^\circ)\supseteq M^*$.

(2) Apply the argument of (1) inside $M^*$.

(3) (a)$\Rightarrow$(b) by (2), and (b)$\Rightarrow$(c) is clear. For (c)$\Rightarrow$(b), note that $C=C_{G^*}(Z(C)^\circ)=M^*$. (b)$\Leftrightarrow$(d) is clear. Levi subgroups are connected.

(4) $Z(C)^\circ$ is a central torus of $C^\circ$, so $Z(C)^\circ\subseteq Z(C^\circ)^\circ$ and $M^*_1\subseteq M^*$. The criterion holds since every Levi subgroup $L$ satisfies $L=C_{G^*}(Z(L)^\circ)$. If $C^\circ=M^*$, then $C\subseteq M^*=C^\circ$.
\end{proof}

Thus $H_s=M$ in case (i). In case (ii), $H_s$ is isomorphic to a Levi subgroup $M_1$ of $M$ dual to $M^*_1$, and $W_s=W(M_1)$. In case (iii), $H_s$ need not be a subgroup of $M$. For example, for $C=\Sp_2\times\Sp_2\subseteq\Sp_4$, the group $H_s=\SO_3\times\SO_3$ corresponds to the non-closed subsystem $\{\pm e_1,\pm e_2\}$ of $B_2$.

\begin{remark}[Rationality]\label{rem:rational}
The groups $C$, $C^\circ$, $M^*$ and $M^*_1$ are $F^*$-stable. However, $M^*$ need not be a Levi factor of an $F^*$-stable parabolic subgroup, which is why we use Lusztig induction. Fix an $F^*$-stable Borel pair $(B,T)$ of $C^\circ$. Each $F^*$-stable component of $C$ contains an element $x$ stabilizing $(B,T)$, by conjugacy of Borel pairs in $C^\circ$. Since $x^{-1}F^*(x)\in T$, Lang's theorem for $T$ gives such a representative $c\in C^{F^*}$. Its image $w_c\in W_M$ normalizes $W_s$, giving an action of $A(s^*)^{F^*}$ on $\Irr(W_s)$ and hence on families.
\end{remark}

\subsection{Springer correspondence and $j$-induction}
We write $\Spr_K(\cO,\mathcal L)$ for the representation of $W(K)$ attached to a Springer pair $(\cO,\mathcal L)$, normalized so that the regular orbit gives the trivial representation, and $\Spr_K(\cO):=\Spr_K(\cO,1)$. Then $b_{\Spr_K(\cO)}=\dim\mathcal B_u$ for $u\in\cO$. The map $\cO\mapsto\Spr_K(\cO)$ is injective, and it is the same for $K$ and for $\tK$ in a regular embedding.

Let $W''$ act on a real vector space $V$ as a reflection group, and let $W'\subseteq W''$ be a reflection subgroup. For $E\in\Irr(W')$, let $b_E$ be the smallest degree in which $E$ occurs in $S(V)$. We say $E$ satisfies (U) if $E$ occurs exactly once in $S^{b_E}(V)$. Special representations satisfy (U) \cite{L79}, \cite[Ch.~5]{GP00}. So does every $\Spr_K(\cO)$, by property~(B) in \cite[\S6]{Som01}. If $E$ satisfies (U), then $\Ind^{W''}_{W'}E$ has a unique constituent $j^{W''}_{W'}(E)$ occurring in $S^{b_E}(V)$. This constituent again satisfies (U), and $j^{W'''}_{W''}\circ j^{W''}_{W'}=j^{W'''}_{W'}$ \cite[5.2]{GP00}.

\begin{lemma}\label{lem:twist}
Let $w\in W''$ normalize $W'$, and let $E^w$ be the twist of $E$ by conjugation. Then $E$ satisfies (U) if and only if $E^w$ does, and in that case $j^{W''}_{W'}(E^w)=j^{W''}_{W'}(E)$.
\end{lemma}

\begin{proof}
The action of $w$ on $S(V)$ preserves degrees and carries $E$-isotypic parts to $E^w$-isotypic parts. Also $\Ind^{W''}_{W'}E^w\cong\Ind^{W''}_{W'}E$.
\end{proof}

\begin{theorem}[Lusztig--Spaltenstein \cite{LS79}]\label{thm:LS}
Let $L\subseteq K$ be a Levi subgroup and $\cO_L\subseteq\mathfrak l$ a nilpotent orbit. Then $\Spr_K(\Ind^{\mathfrak k}_{\mathfrak l}\cO_L)=j^{W(K)}_{W(L)}\Spr_L(\cO_L)$. Moreover $\dim\Ind^{\mathfrak k}_{\mathfrak l}\cO_L=\dim\cO_L+\dim\mathfrak k-\dim\mathfrak l$, and $\Ind^{\mathfrak k}_{\mathfrak l}$ preserves the closure order.
\end{theorem}

\subsection{Lusztig--Spaltenstein duality}
For $E\in\Irr(W)$, let $E^\sharp$ be the special representation in the family of $E$, and put $\widehat E:=(E\otimes\sgn)^\sharp$. Let $K,K^\vee$ be dual groups with Weyl group $W$. For any nilpotent orbit $\cO^\vee\subseteq\mathfrak k^\vee$, let $d_K(\cO^\vee)$ be the special orbit of $\mathfrak k$ with
\[
\Spr_K\bigl(d_K(\cO^\vee)\bigr)=\widehat{\Spr_{K^\vee}(\cO^\vee)}.
\]
This is the duality of Lusztig, Spaltenstein and Barbasch--Vogan \cite{Spa82,BV85}, and it is an order-reversing involution on special orbits. We take this formula as the definition of $d_K$ on all orbits. (One also has $d_K(\cO^\vee)=d_K((\cO^\vee)_{\mathrm{sp}})$, where $(\cO^\vee)_{\mathrm{sp}}$ is the special orbit whose special piece contains $\cO^\vee$, because $\Spr(\cO^\vee)$ lies in the family of $\Spr((\cO^\vee)_{\mathrm{sp}})$ \cite{L97}, \cite[\S2.2]{AS07}; we do not use this.) For a Levi subgroup $L^\vee\subseteq K^\vee$ with dual $L\subseteq K$, and any nilpotent orbit $\cO^\vee\subseteq\mathfrak l^\vee$, special or not,
\begin{equation}\label{eq:BV}
d_K\bigl(\Sat^{\mathfrak k^\vee}_{\mathfrak l^\vee}\cO^\vee\bigr)=\Ind^{\mathfrak k}_{\mathfrak l}d_L(\cO^\vee)
\end{equation}
\cite[Prop.~A2]{BV85}; see \cite[Prop.~2.11(iii)]{MMY}, where it is stated for all orbits. It is also the case $\bar c=1$ of \cite[Prop.~2.12(ii)]{MMY}, combined with Proposition~\ref{prop:sommers}(1).

We need $d_K$ on non-special orbits because saturation does not preserve specialness. For instance, the regular orbit of $\mathfrak{gl}_1\oplus\mathfrak{sp}_2$ saturates to the non-special orbit $(2,1,1)$ of $\mathfrak{sp}_4$; see Remark~\ref{rem:nonspecial} for a character realizing this.

We have $\widehat{\widehat E}=E^\sharp$. For special $E$ one has $\widehat E=E\otimes\sgn$, unless some tensor factor of $E$ lies in an exceptional family of a Weyl group of type $E_7$ or $E_8$ \cite{L79}. These are the families containing the representations of dimension $512$, resp.\ $4096$, and for them $E\otimes\sgn$ is not special \cite[1.6(b)]{L14}. Hence we keep the $\sharp$.

\subsection{Regular embeddings and families}\label{ss:regemb}
A regular embedding $G\hookrightarrow\tG$ is an $F$-equivariant closed embedding into a connected reductive group with connected centre and the same derived subgroup \cite{L88}, \cite[\S11.3]{DM20}. Then $\tG=G\cdot Z(\tG)$. Dually, there is a surjection $\iota^*:\tG^*\to G^*$ whose kernel $Z$ is a central torus. The group $\tM=M\cdot Z(\tG)$ is an $F$-stable Levi subgroup with connected centre, and $\tM^*=(\iota^*)^{-1}(M^*)$. Choose $\ts\in\tG^{*F^*}$ with $\iota^*(\ts)=s^*$, and put $\tC:=C_{\tG^*}(\ts)$. Then $\tC$ is connected, $\iota^*(\tC)=C^\circ$, $\tC\subseteq\tM^*$ and $W(\tC)=W_s$.

Let $\tK$ have connected centre, and let $\widetilde t^*\in\tK^{*F^*}$ be semisimple. For $\tchi\in\cE(\tK^F,\widetilde t^*)$, Lusztig \cite[4.23, 5.25, 6.17]{L84} attaches an $F$-stable family $\cF(\tchi)$ of $\Irr(W(C_{\tK^*}(\widetilde t^*)))$. It is characterized by the almost characters $R_E(\widetilde t^*)$ that $\tchi$ meets, so it does not depend on the choice of a Jordan decomposition. We write $E(\tchi)$ for its special member.

\begin{lemma}\label{lem:regemb}
Let $K\in\{G,M\}$, let $\tK\in\{\tG,\tM\}$ correspondingly, and let $\chi\in\cE(K^F,s^*)$.
\begin{enumerate}
\item There is $\tchi\in\cE(\tK^F,\ts)$ lying over $\chi$, and $\Res^{\tK^F}_{K^F}\tchi=\sum_{i=1}^k{}^{g_i}\chi$ with $g_i\in\tK^F$ \cite{L88}.
\item For every unipotent class $\cO$, $\sum_{u\in\cO^F}\tchi(u)=k\sum_{u\in\cO^F}\chi(u)$. Hence $C_\chi=C_{\tchi}$ whenever either exists.
\item $\WF(\chi)=\WF(\tchi)$.
\item $\Res\circ D_{\tK}=D_K\circ\Res$.
\item $\Res\circ R^{\tG}_{\tM}=R^G_M\circ\Res$, and $\varepsilon_{\tG}\varepsilon_{\tM}=\varepsilon_G\varepsilon_M$. If $\widetilde\sigma$ lies over $\sigma$, then $\pm R^{\tG}_{\tM}\widetilde\sigma$ lies over $\pm R^G_M\sigma$.
\item The families $\cF(\tchi)$, for $\tchi\in\cE(\tK^F,\ts)$ lying over $\chi$, form a single $A(s^*)^{F^*}$-orbit $\cF(\chi)$. Moreover, $\cF(D_K\chi)=\cF(\chi)\otimes\sgn$ and $\cF(\pm R^G_M\sigma)=\cF(\sigma)$.
\end{enumerate}
\end{lemma}

\begin{proof}
(1) The constituents of restrictions of elements of $\cE(\tK^F,\ts)$ are exactly the elements of $\cE(K^F,s^*)$, and restriction is multiplicity free \cite{L88}, \cite[\S11.3]{DM20}.

(2) Unipotent elements lie in the derived group. Since $\tK=K\cdot Z(\tK)$, each $\cO^F$ is $\tK^F$-stable.

(3) For the generalized Gelfand--Graev representations we have $\Gamma^{\tK}_u=\Ind^{\tK^F}_{K^F}\Gamma^K_u$ \cite{Kaw87}, \cite[proof of Lemma~14.12]{Tay16}. By Frobenius reciprocity and (1), $\langle\tchi,\Gamma^{\tK}_u\rangle=\sum_i\langle\chi,\Gamma^K_{g_i^{-1}ug_i}\rangle$, which is a sum of non-negative integers.

(4) $\tK^F=K^F\widetilde P^F$ for every $F$-stable parabolic subgroup $\widetilde P$. Hence restriction commutes with Harish-Chandra induction and restriction.

(5) See \cite{Bon06}, \cite[\S11.3]{DM20}. The signs agree since the semisimple $\Fq$-ranks agree.

(6) Two characters in $\cE(\tK^F,\ts)$ over $\chi$ differ by a linear character $\hat z$ of $\tK^F/K^F$, with $z\in Z^{F^*}$ and $\ts z=\widetilde c\,\ts\,\widetilde c^{-1}$ for some $\widetilde c\in\tK^{*F^*}$. Twisting by $\hat z$ and conjugating the new label back by $\widetilde c^{-1}$ carries the family to its translate by the component of $\iota^*(\widetilde c^{-1})$ \cite[\S\S8--11]{L88}, \cite{Bon06}. Conversely, for each element of $A(s^*)^{F^*}$ choose $c$ as in Remark~\ref{rem:rational} and lift it to $\widetilde c\in\tK^{*F^*}$ by Lang's theorem for $Z$. Then $z=\widetilde c\,\ts\,\widetilde c^{-1}(\ts)^{-1}\in Z^{F^*}$. Twisting by $\hat z$ preserves the series and the restriction to $K^F$, so all translates occur.

Next, $D_{\tK}R_{\widetilde T_w}\theta=\varepsilon_{\tK}\varepsilon_{\widetilde T_w}R_{\widetilde T_w}\theta$ \cite[Ch.~7]{DM20}, so $D_{\tK}R_E=\pm R_{E\otimes\sgn}$; with (4) this gives the second statement. Finally, $R^{\tG}_{\tM}R^{\tM}_{\widetilde T}\theta=R^{\tG}_{\widetilde T}\theta$, and $\pm R^{\tG}_{\tM}$ is an isometry on $\cE(\tM^F,\ts)$. Using the same $F^*$-stable Borel pair of $\tC$ to index the tori on both sides, induction thus carries the corresponding almost characters to one another up to a nonzero scalar. Hence $\cF(\pm R^{\tG}_{\tM}\widetilde\sigma)=\cF(\widetilde\sigma)$. Now apply (5).
\end{proof}

\subsection{The nilpotent parameter}

\begin{definition}\label{def:param}
Let $K\in\{G,M\}$ and $\chi\in\cE(K^F,s^*)$. Choose $\mathbf F\in\cF(\chi)$ with special member $E$. The \emph{nilpotent parameter} of $\chi$ is the special orbit $\cO^\vee_\chi\subseteq\cc$ with $\Spr_{C^\circ}(\cO^\vee_\chi)=\widehat E$, taken up to $C$-conjugacy. By Remark~\ref{rem:rational}, it does not depend on the choice of $\mathbf F$.
\end{definition}

The Steinberg character of $H_s^F$ has family $\{\sgn\}$, so its parameter is the principal orbit. The trivial character has parameter $0$.

\begin{lemma}\label{lem:param}
Let $\pi=\pm R^G_M\sigma$, and let $E$ be the special member of some $\mathbf F\in\cF(\pi)$. Use the representatives given by $\mathbf F$ for $\pi,\sigma$ and by $\mathbf F\otimes\sgn$ for their duals.
\begin{enumerate}
\item $\cO^\vee_\sigma=\cO^\vee_\pi$, and $\Spr_{C^\circ}(\cO^\vee_\pi)=\widehat E$.
\item $\ODpi:=\cO^\vee_{D_G\pi}=\cO^\vee_{D_M\sigma}$, and $\Spr_{C^\circ}(\ODpi)=E$.
\item If $\mathbf F\otimes\sgn=\mathbf F$ (e.g.\ if $\mathbf F$ is the family of a cuspidal unipotent character), then $\ODpi=\cO^\vee_\pi$.
\end{enumerate}
\end{lemma}

\begin{proof}
By Lemma~\ref{lem:regemb}(6), $\cF(\sigma)=\cF(\pi)$ and $\cF(D_G\pi)=\cF(D_M\sigma)=\cF(\pi)\otimes\sgn$. The special member of $\mathbf F\otimes\sgn$ is $\widehat E$, and $\widehat{\widehat E}=E$.
\end{proof}

\begin{remark}[Normalization]\label{rem:norm}
This matches the Kazhdan--Lusztig convention for $p$-adic groups \cite{KL87}: the Steinberg representation has principal parameter, and the trivial representation has $N=0$. Let $G(\mathcal K)$ be split over a nonarchimedean local field $\mathcal K$ with residue field $\Fq$, let $P=G(\mathfrak o)$, and let $U_P$ be its pro-unipotent radical. For $V=\St_{G(\mathcal K)}$, taking $U_P$-invariants in the usual parabolic quotient presentation gives $V^{U_P}=\St_{G(\Fq)}$ by exactness and the Iwasawa decomposition. Similarly $1^{U_P}=1$ \cite{KL13a,KL13b}. So in these two cases, Definition~\ref{def:param} assigns to $V^{U_P}$ the parameter of $V$. For a general unipotent $V$, the constituents of $V^{U_P}$ can have different parameters, and the relation is only heuristic.
\end{remark}

\section{The wavefront formula}

For $\chi\in\Irr(K^F)$, put $a_\chi:=v_p(\chi(1))/v_p(q)$, so that $\chi(1)_p=q^{a_\chi}$.

\begin{theorem}[Lusztig \cite{L92}, Geck {\cite[Thm.~1.4]{Gec96}}]\label{thm:L92}
Let $\tK$ have connected centre, with $p,q$ as in Hypothesis~\ref{hyp}, and let $\tchi\in\cE(\tK^F,\widetilde t^*)$. Then $\tchi$ has a unipotent support $C_{\tchi}$: the $F$-stable unipotent class of maximal dimension on whose $F$-points the average of $\tchi$ is nonzero. It satisfies
\[
\Spr_{\tK}(C_{\tchi})=j^{W(\tK)}_{W(C_{\tK^*}(\widetilde t^*))}E(\tchi),\qquad \dim\mathcal B_u=a_{\tchi}\quad(u\in C_{\tchi}).
\]
\end{theorem}

\begin{theorem}[Kawanaka, Lusztig \cite{Kaw87,L92}; see also {\cite[Thm.~14.10, Lemma~14.15]{Tay16}}]\label{thm:KL}
In the setting of Theorem~\ref{thm:L92}, $\WF(\tchi)$ is the unipotent support of $D_{\tK}\tchi$.
\end{theorem}

The following reduction along a regular embedding is contained in \cite{GM00,Tay13}; we include it for completeness.

\begin{corollary}\label{cor:support}
Assume Hypothesis~\ref{hyp}. Let $K\in\{G,M\}$ and $\chi\in\cE(K^F,s^*)$, and let $E$ be the special member of some $\mathbf F\in\cF(\chi)$. Then $\Spr_K(C_\chi)=j^{W(K)}_{W_s}(E)$, and $\dim\mathcal B_u=a_\chi$ for $u\in C_\chi$. Moreover, $\WF(\chi)$ is the unipotent support of $D_K\chi$.
\end{corollary}

\begin{proof}
Choose $\tchi$ over $\chi$ with $\cF(\tchi)=\mathbf F$, apply Theorem~\ref{thm:L92} to $\tK$, and use Lemma~\ref{lem:regemb}(2). The result does not depend on $\mathbf F$, by Lemma~\ref{lem:twist}, since $w_c\in W_M\subseteq W(K)$. For the $a$-value, $\deg\tchi=k\deg\chi$ by Lemma~\ref{lem:regemb}(1), where $k$ divides $[\tK^F:K^F]$ by Clifford theory. This index is prime to $p$ since $\tK^F/K^F$ embeds in the group of $F$-points of the torus $\tK/K$. Hence $a_\chi=a_{\tchi}$ \cite[\S5.4]{Gec96}. For the last statement, combine Lemma~\ref{lem:regemb}(3), (4) and (2) with Theorem~\ref{thm:KL}.
\end{proof}

\begin{theorem}\label{thm:main}
Assume Hypothesis~\ref{hyp}, and let $\pi=\pm R^G_M\sigma$. Let $K\in\{G,M\}$, with $\chi=\pi$ or $\chi=\sigma$ respectively. Choose $\mathbf F\in\cF(\pi)$ with special member $E$ and use the representative of $\ODpi$ in Lemma~\ref{lem:param}(2). Then
\begin{equation}\label{eq:main}
\Spr_K\bigl(\WF(\chi)\bigr)=j^{W(K)}_{W_s}\Bigl(\Spr_{H_s}\bigl(d_{H_s}(\ODpi)\bigr)\Bigr).
\end{equation}
In terms of Sommers' duality (Remark~\ref{rem:sommers}),
\[
\WF(\pi)=d_S^G\bigl(\Sat^{\g^*}_{\cc}\ODpi,s^*\bigr),\qquad
\WF(\sigma)=d_S^M\bigl(\Sat^{\m^*}_{\cc}\ODpi,s^*\bigr).
\]
\end{theorem}

\begin{proof}
By Corollary~\ref{cor:support}, $\WF(\chi)$ is the unipotent support of $D_K\chi$. The orbit $\cF(D_K\chi)$ contains $\mathbf F\otimes\sgn$, with special member $\widehat E$. Hence $\Spr_K(\WF(\chi))=j^{W(K)}_{W_s}(\widehat E)$. By Lemma~\ref{lem:param}(2) and \S2.3, $\Spr_{H_s}(d_{H_s}(\ODpi))=\widehat E$. The $j$-induced representation is independent of $\mathbf F$ by Lemma~\ref{lem:twist}.
\end{proof}

Theorem~\ref{thm:main} is a reformulation of Theorems~\ref{thm:L92} and~\ref{thm:KL}; its content lies in the interpretation.

\begin{remark}[Sommers' duality]\label{rem:sommers}
Let $\bar K$ be adjoint, and consider a pair $(\cO,\bar c)$, where $\cO\subseteq\bar{\mathfrak k}$ is a nilpotent orbit and $\bar c$ is a conjugacy class in $A_{\bar K}(\cO)$. Choose $e\in\cO$ and a semisimple $t\in Z_{\bar K}(e)$ representing $\bar c$. Put $L=Z_{\bar K}(t)^\circ$ and $\cO_L=L\cdot e$, and let $L^\vee$ have root datum dual to $L$. Then $d_S(\cO,\bar c)$ is the orbit of the dual Lie algebra with Springer representation $j^W_{W(L)}\Spr_{L^\vee}(d_{L^\vee}(\cO_L))$ \cite{Som01}; see \cite[\S2.8]{MMY} for this formulation.

For $K\in\{G,M\}$, put $\bar K=K^*_{\mathrm{ad}}$ and let $\rho:K^*\to\bar K$ be the adjoint projection. Take $N\in\ODpi$, $e=d\rho(N)$ and $t=\rho(s^*)$. For a maximal torus $T$ containing $s^*$, the roots of $(C^\circ,T)$ and $(L,\rho(T))$ are both given by $\alpha(s^*)=1$. Thus $\rho(C^\circ)=L$ and $\rho$ induces a central isogeny on derived groups. Central tori contribute neither roots nor nonzero nilpotents. Hence $\cO_L$ corresponds to $\ODpi$, and $L^\vee$ and $H_s$ have the same Weyl group and Springer representations for trivial local systems \cite[Prop.~5 and its proof]{McNS}. Sommers' recipe therefore gives the right side of \eqref{eq:main}, with $\bar c$ the class of $t$ in $A_{K^*_{\mathrm{ad}}}(\Sat\ODpi)$.
\end{remark}

\begin{remark}[A form without Alvis--Curtis duality]\label{rem:noAC}
By Lemma~\ref{lem:param}(1), \eqref{eq:main} reads
\[
\Spr_K(\WF(\chi))=j^{W(K)}_{W_s}\Spr_{C^\circ}(\cO^\vee_\pi).
\]
\end{remark}

\begin{corollary}\label{cor:ind}
Assume Hypothesis~\ref{hyp}. Then $\WF(\pi)=\Ind^{\g}_{\m}\WF(\sigma)$ for $\pi=\pm R^G_M\sigma$.
\end{corollary}

\begin{proof}
By \eqref{eq:main}, transitivity of $j$-induction and Theorem~\ref{thm:LS},
\[
\Spr_G(\Ind^{\g}_{\m}\WF(\sigma))=j^W_{W_M}j^{W_M}_{W_s}(\widehat E)=j^W_{W_s}(\widehat E)=\Spr_G(\WF(\pi)).\qedhere
\]
\end{proof}

Equivalently, Sommers' duality is compatible with saturation from a Levi subgroup containing $s^*$, in the form $d^G_S\circ\Sat^{G^\vee}_{L^\vee}=\Ind^G_L\circ d^L_S$ \cite[Prop.~2.12(ii)]{MMY}. Since $\Ind^{\g}_{\m}$ is not injective, $\WF(\sigma)$ carries more information than $\WF(\pi)$.

\begin{example}[$\GL_5$]\label{ex:GL5}
Let $s^*\in\GL_5(\Fq)$ have eigenvalues $(\alpha,\alpha,\alpha,\beta,\beta)$ with $\alpha\ne\beta$. Then $C=M^*\cong\GL_3\times\GL_2$ and $M\cong\GL_3\times\GL_2$. Label the unipotent characters of $\GL_m$ as $\chi_\lambda$ with $\chi_{(m)}=1$; then $\WF(\chi_\lambda)=\lambda^t$. This is classical; it is also the case $C=M^*$ of Proposition~\ref{prop:yes} below. Let $\sigma=\chi_{(2,1)}\boxtimes\St_2$ and $\sigma'=\St_3\boxtimes1$, twisted by the linear characters attached to $\alpha$ and $\beta$. Here $\chi_{(2,1)}$ is the unipotent character of $\GL_3$ of degree $q(q+1)$. Then
\[
\WF(\sigma)=(2,1)\times(2),\qquad \WF(\sigma')=(3)\times(1,1).
\]
Induction in type $A$ adds partitions part by part, so $\WF(\pi)=\WF(\pi')=(4,1)$. Since the two factors of $M$ have different ranks, $N_G(M)=M$. So the two orbits of $\m$ are not conjugate, and $\WF(\sigma)$ separates $\pi$ from $\pi'$, whereas $\WF$ does not.

Compare $\GL_4$ with eigenvalues $(\alpha,\alpha,\beta,\beta)$ for distinct $\alpha,\beta\in\Fq^\times$. There the analogous pair $(2)\times(1,1)$, $(1,1)\times(2)$ is exchanged by $N_G(M)$, and the extra information carried by $\WF(\sigma)$ is only the labelling of the factors by the eigenvalues of $s^*$.
\end{example}

\section{Equality with Lusztig-Spaltenstein dual}

\begin{proposition}\label{prop:yes}
Assume Hypothesis~\ref{hyp}, and assume that $C^\circ$ is a Levi subgroup of $G^*$. Let $M_1\subseteq M$ be dual to $C^\circ=M^*_1$. Then
\[
\WF(\sigma)=\Ind^{\m}_{\m_1}d_{M_1}(\ODpi)=d_M\bigl(\Sat^{\m^*}_{\cc}\ODpi\bigr),\qquad \WF(\pi)=d_G\bigl(\Sat^{\g^*}_{\cc}\ODpi\bigr).
\]
If $C=M^*$, then $M_1=M$.
\end{proposition}

\begin{proof}
Here $H_s\cong M_1$ and $W_s=W(M_1)$. Combine Theorem~\ref{thm:main}, Theorem~\ref{thm:LS}, \eqref{eq:BV} and the injectivity of $\Spr$.
\end{proof}

This covers every series of $\GL_n$ and $\mathrm U_n$, where $C=M^*$, and of $\mathrm{SL}_n$ and $\mathrm{SU}_n$, where $C^\circ$ is a Levi subgroup (Lemma~\ref{lem:classical}).

\begin{example}[$\GL_3$]\label{ex:GL3}
Let $s^*$ have eigenvalues $(\alpha,\alpha,\beta)$ for distinct $\alpha,\beta\in\Fq^\times$, so $C=M^*=M=\GL_2\times\GL_1$. Let $\chi,\psi$ correspond to $\alpha,\beta$, respectively. For $\sigma=(\chi\circ\det)\boxtimes\psi$, the parameter $\ODpi$ is regular, and $\WF(\sigma)=0=d_M(\Oreg)$. For $\sigma'=(\chi\circ\det)\St_2\boxtimes\psi$, we have $\cO^\vee_{D\pi'}=0$ and $\WF(\sigma')=\Oreg$.
\end{example}

\begin{example}[$\mathrm{SL}_2$; case (ii)]\label{ex:SL2}
Let $q$ be odd, $G=\mathrm{SL}_2$, $G^*=\mathrm{PGL}_2$, and let $s^*$ be the image of $\mathrm{diag}(1,-1)$. Then $C=N_{G^*}(T^*)$, $C^\circ=T^*$, $A(s^*)\cong\mathbb Z/2$ and $M=G$. The series consists of the two characters of degree $(q+1)/2$. Here $W_s=1$ and $\ODpi=0$. So $\WF(\pi)$ has Springer representation $j^{S_2}_1(1)=1$, i.e.\ it is regular, in agreement with $d_G(0)$. This is the case $n=1$, $\kappa=+$ of Proposition~\ref{prop:Sp2n}. The case $\kappa=-$ gives the two characters of degree $(q-1)/2$.
\end{example}

\begin{example}[$\Sp_4$; case (ii)]\label{ex:Sp4}
Let $q$ be odd, $G=\Sp_4$ and $G^*=\SO_5=\SO(V)$. Let $s^*$ be an involution with $\dim V_1=3$ and $\dim V_{-1}=2$, where $V_{-1}$ has Witt type $\kappa\in\{\pm\}$. Then $C=S(\Or(V_1)\times\Or(V_{-1}))$, $C^\circ=\SO_3\times\SO^\kappa_2$ and $A(s^*)\cong\mathbb Z/2$. An element with determinant $-1$ on both factors inverts $\SO^\kappa_2$, so $Z(C)^\circ=1$ and $M=G$. The group $C^\circ$ is a Levi subgroup, and $M_1=\Sp_2\times T^\kappa$.

Let $\pi$ have $\cF(\pi)=\{\{1\}\}$. There are two such characters, both of degree
\[
\frac{|\SO_5(q)|_{p'}}{2\,|\SO_3(q)|_{p'}\,|\SO^\kappa_2(q)|}=\frac{(q+\kappa)(q^2+1)}{2}.
\]
Here $\ODpi$ is regular in $\cc$, and $\Sat^{\mathfrak{so}_5}\ODpi=(3,1,1)$. Since $W_s=\langle s_{2e_1}\rangle$ and $b(\sgn)=1$, the orbit $\WF(\pi)$ has $\dim\mathcal B_u=1$. Hence $\WF(\pi)=(2,2)=\Ind^{\mathfrak{sp}_4}_{\mathfrak{sp}_2\oplus\mathfrak t}(0)=d_G(3,1,1)$, and $a_{D\pi}=1$. The element $s^*$ acts by $+1$ on the multiplicity space of the part $3$ and by $-I_2$ on that of the part $1$. So it lies in the identity component of the reductive centralizer, and $\bar c_G=1$, in accordance with Theorem~\ref{thm:criterion}.
\end{example}

\begin{remark}\label{rem:St}
If $\cF(\pi)$ is the family of $\St_{C^\circ}$, then $\ODpi=0$, and both sides of Question~\ref{q:main} are regular, even in case (iii).
\end{remark}

\section{Interesting examples}\label{sec:counter}

\subsection{$\SO_5$}

\begin{proposition}\label{prop:SO5}
Assume Hypothesis~\ref{hyp}. Let $q$ be odd, let $G=\SO_5$ be split with $G^*=\Sp_4$, and let $s^*$ be an involution whose eigenspaces are two nondegenerate planes. Let $\pi$ have $\cF(\pi)=\{\{1\}\}$. Then $M=G$, $\ODpi=\Oreg(\mathfrak{sp}_2\oplus\mathfrak{sp}_2)$, and
\[
\WF(\pi)=(2,2,1),\qquad d_G(\Sat\ODpi)=d_G(2,2)=(3,1,1).
\]
The orbit $(2,2,1)$ is not special.
\end{proposition}

\begin{proof}
\emph{Setup.} $C=\Sp_2\times\Sp_2$ is connected with finite centre, so $M=G$.

\emph{Degree.} $\deg\pi=(q^2-1)(q^4-1)/(q^2-1)^2=q^2+1$ and $\deg D_G\pi=q^2(q^2+1)$. Hence $a_{D\pi}=2$.

\emph{By dimension.} The orbits $(5)$, $(3,1,1)$, $(2,2,1)$, $(1^5)$ have dimensions $8,6,4,0$, and $\dim\mathcal B_u=\tfrac12(8-\dim\cO)$. Hence $\WF(\pi)=(2,2,1)$.

\emph{By Theorem~\ref{thm:main}.} $W_s=\langle s_{e_1},s_{e_2}\rangle$. Label $\Irr W(B_2)$ by bipartitions, with trivial representation $((2),\varnothing)$ and sign $(\varnothing,(1,1))$. The character $(\varnothing,(2))$ is $-1$ on $s_{e_i}$ and $+1$ on $s_{e_1\pm e_2}$. It has $b=2$ and restricts to $\sgn$ on $W_s$. Hence $j^{W(B_2)}_{W_s}(\sgn)=(\varnothing,(2))$.

\emph{Springer correspondence.} Pad $\lambda$ with zeros to $2m+1$ parts $\lambda_1\le\dots\le\lambda_{2m+1}$, and add $(0,1,\dots,2m)$. Write the $m+1$ odd results as $2\xi^*_i+1$ and the $m$ even ones as $2\eta^*_i$, in increasing order. Put $\xi_i=\xi^*_i-(i-1)$ and $\eta_i=\eta^*_i-(i-1)$. For $(2,2,1)$ we get $(1,2,2)+(0,1,2)=(1,3,4)$, so $\xi^*=(0,1)$, $\xi=\varnothing$ and $\eta=(2)$. Similarly $(5)\mapsto((2),\varnothing)$, $(3,1,1)\mapsto((1),(1))$ and $(1^5)\mapsto(\varnothing,(1,1))$.

\emph{Dual.} For a $C$-partition, $d_G(\lambda)=((\lambda^t)^+)_B$. Here $(2,2)^t=(2,2)$, so this gives $(2,2)\mapsto(3,2)\mapsto(3,1,1)$.

\emph{Non-specialness.} The middle family of $W(B_2)$ is $\{((1),(1)),((1,1),\varnothing),(\varnothing,(2))\}$, and its special member is $((1),(1))=\Spr(3,1,1)$.
\end{proof}

\begin{remark}\label{rem:SO5class}
The element $s^*$ acts by $\mathrm{diag}(1,-1)$ on the multiplicity space of the part $2$ of $(2,2)$, so its class in $A((2,2))\cong\mathbb Z/2$ is nontrivial. By Theorem~\ref{thm:criterion} its image in $\Abar((2,2))$ is also nontrivial, since $\dim(2,2,1)=4\ne6=\dim(3,1,1)$.
\end{remark}

\subsection{The Weil characters of $\Sp_{2n}$}

\begin{proposition}\label{prop:Sp2n}
Assume Hypothesis~\ref{hyp}. Let $q$ be odd, $n\ge1$, $G=\Sp_{2n}$, and $G^*=\SO(V)$ with $\dim V=2n+1$. Let $\kappa\in\{\pm\}$, and let $s^*$ be an involution with $\dim V_{-1}=2n$, where $V_{-1}$ has Witt type $\kappa$. Then $C\cong\Or^\kappa_{2n}$, $C^\circ\cong\SO^\kappa_{2n}$, $A(s^*)\cong\mathbb Z/2$, $M=G$ and $H_s\cong\SO^\kappa_{2n}$. Let $\pi$ have $\cF(\pi)=\{\{1\}\}$.
\begin{enumerate}
\item There are two such $\pi$, both of degree $(q^n+\kappa)/2$.
\item $\ODpi=\Oreg(\mathfrak{so}_{2n})=(2n-1,1)$, and $\Sat^{\mathfrak{so}_{2n+1}}\ODpi=(2n-1,1,1)$, which is special.
\item $\WF(\pi)=(2,1^{2n-2})$, the minimal orbit.
\item $d_G(2n-1,1,1)=(2,2,1^{2n-4})$ if $n\ge2$, and $d_G(2n-1,1,1)=(2)$ if $n=1$.
\item For $n\ge2$, the orbit $(2,1^{2n-2})$ is not special, and $\WF(\pi)\ne d_G(\Sat\ODpi)$.
\end{enumerate}
\end{proposition}

\begin{proof}
$C=S(\Or(V_1)\times\Or(V_{-1}))\cong\Or(V_{-1})$ has finite centre, so $M=G$.

(1) The trivial character of $C^{\circ F^*}$ has two extensions to $C^{F^*}$ \cite{L88}, and $[\SO_{2n+1}(q):\SO^\kappa_{2n}(q)]_{p'}=q^n+\kappa$.

(2) The transpose $(3,1^{2n-2})$ is a $B$-partition, so $(2n-1,1,1)$ is special \cite[\S6.3]{CM93}.

(3) We have $\Spr_G(\WF(\pi))=j^{W(C_n)}_{W(D_n)}(\sgn)$. Here $W(D_1)=1$. Let $\nu$ be the character of order $2$ of $W(C_n)/W(D_n)$. Then $\Ind\sgn=\sgn\oplus\omega$ with $\omega=\sgn\otimes\nu$. The $b$-value of a linear character is the number of reflections on which it is $-1$. Hence $b(\omega)=n(n-1)=b_{W(D_n)}(\sgn)$, while $b(\sgn)=n^2$. So $\dim\mathcal B_u=n(n-1)$ and $\dim\WF(\pi)=2n$, and the only orbit of this dimension is $(2,1^{2n-2})$.

(4) For a $B$-partition, $d_G(\lambda)=((\lambda^t)^-)_C$. For $n\ge2$: $(3,1^{2n-2})\mapsto(3,1^{2n-3})\mapsto(2,2,1^{2n-4})$. For $n=1$: $(1,1,1)^t=(3)\mapsto(2)$, which is already a $C$-partition.

(5) A $C$-partition is special if and only if its transpose is a $C$-partition \cite[\S6.3]{CM93}, and $(2n-1,1)$ is not a $C$-partition.
\end{proof}

\begin{remark}\label{rem:weil}
(a) For $q$ odd, the two Weil representations of $\Sp_{2n}(q)$ decompose into four irreducible Weil characters, two of degree $(q^n+1)/2$ and two of degree $(q^n-1)/2$. The characters of Proposition~\ref{prop:Sp2n}, for $\kappa=\pm$, are exactly these four Weil characters. Indeed, the two labels for each $\kappa$ are $1$ and $\det$ on $\Or^\kappa_{2n}(q)$, both trivial on $\SO^\kappa_{2n}(q)$ \cite[proof of Prop.~4.9, (4.10) and Example~7.13]{Pan}. For $n\ge3$ and $(n,q)\ne(3,3)$ see also \cite[Lemma~7.2]{KT09} and \cite[Thm.~5.2]{TZ96}. Hence Proposition~\ref{prop:Sp2n}(3) says that the Weil characters have minimal wavefront set. This is the finite-field shadow of the minimality of the wavefront set of the oscillator representation.

(b) The two characters in (1) of the same degree have the same nilpotent parameter and geometric wavefront set. See Remark~\ref{rem:fibres}.

(c) Assume $n\ge2$. The non-special orbit arises because $C^\circ=\SO_{2n}$ is a pseudo-Levi subgroup of $\SO_{2n+1}$ that is not a Levi subgroup; the component group $A(s^*)=C/C^\circ$ plays no role here. What matters is the class of $s^*$ in $\Abar((2n-1,1,1))$, the canonical quotient of the component group of the orbit, which is a different group. The element $s^*$ acts by $-1$ on the multiplicity space of the part $2n-1$ and by $\mathrm{diag}(1,-1)$ on that of the part $1$. So it lies in the non-identity component, and its image in $\Abar$ is nontrivial by Theorem~\ref{thm:criterion}.
\end{remark}

\subsection{$\SO_7$: special but not dual}

\begin{proposition}\label{prop:SO7}
Assume Hypothesis~\ref{hyp}. Let $q\ge5$ be odd, let $G=\SO_7$ be split with $G^*=\Sp_6=\Sp(V)$, and let $\lambda\in\Fq^\times\smallsetminus\{\pm1\}$. Let $s^*$ have eigenspaces $V_1,V_{-1}$ (nondegenerate planes) and $V_\lambda,V_{\lambda^{-1}}$ (lines). Let $\pi$ have $\cF(\pi)$ the trivial family. Then:
\begin{enumerate}
\item $C=\Sp_2\times\Sp_2\times\GL_1$, $M^*=\Sp_4\times\GL_1$, $M=\SO_5\times\GL_1$ and $H_s=\SO_3\times\SO_3\times\GL_1$;
\item $\WF(\sigma)=(2,2,1)\times0$, and $\WF(\pi)=(3,3,1)$, which is special;
\item $\Sat^{\mathfrak{sp}_6}_{\cc}\ODpi=(2,2,1,1)$, which is special, and $d_G(2,2,1,1)=(5,1,1)$;
\item the class of $s^*$ in $\Abar_{\Sp_6}((2,2,1,1))\cong\mathbb Z/2$ is nontrivial.
\end{enumerate}
\end{proposition}

\begin{proof}
(1) follows from Lemma~\ref{lem:classical}.

(2) On the factor $\SO_5$, $\sigma$ is the character of Proposition~\ref{prop:SO5}. By Corollary~\ref{cor:ind}, $\WF(\pi)=\Ind^{\mathfrak{so}_7}_{\mathfrak{so}_5\oplus\mathfrak{gl}_1}((2,2,1)\times0)$. Adding $2$ to the largest part and taking the $B$-collapse gives $(4,2,1)\mapsto(3,3,1)$. The orbit is special since its transpose $(3,2,2)$ is a $B$-partition. Also, $j^{W(B_3)}_{\langle s_{e_1},s_{e_2}\rangle}(\sgn)$ has $b=2$: the sign character of $\langle s_{e_1},s_{e_2}\rangle$ occurs in $S^2(V)$, on the monomial $x_1x_2$, and it does not occur in degrees $0$ and $1$. So $\dim\WF(\pi)=14$. The orbits of $\mathfrak{so}_7$ have dimensions
\[
\begin{gathered}
(7):18,\quad (5,1,1):16,\quad (3,3,1):14,\quad (3,2,2):12,\\
(3,1^4):10,\quad (2,2,1^3):8,\quad (1^7):0.
\end{gathered}
\]

(3) We compute $(2,2,1,1)^t=(4,2)\mapsto(5,2)\mapsto(5,1,1)$. The transpose $(4,2)$ is a $C$-partition, so $(2,2,1,1)$ is special.

(4) The reductive centralizer of $N\in(2,2,1,1)$ is $\Or_2\times\Sp_2$, and $s^*$ acts by $\mathrm{diag}(1,-1)$ on the multiplicity space of the part $2$. So its class in $A=\mathbb Z/2$ is nontrivial. The central element $-1$ lies in the identity component, so the same holds in the adjoint group. Finally $\Abar=A$ by \cite[Def.~5.17, Cor.~5.19]{MMY}, since $2$ is an even part of even height.
\end{proof}

\begin{remark}\label{rem:SO7rep}
The element $t=(\mathrm{diag}(1,-1),1)\in\Or_2\times\Sp_2$ represents the same class. It has $Z(t)^\circ=\Sp_2\times\Sp_4$, with $\cO_L=(2)\times(2,1,1)$. The dual in $\SO_3\times\SO_5$ is $(1^3)\times(3,1,1)$, with $b=1+1=2$. This gives $(3,3,1)$ again, illustrating that $d_S$ does not depend on the representative of the class.
\end{remark}

At the level of $M$, Proposition~\ref{prop:SO7} reduces to Proposition~\ref{prop:SO5}: $\WF(\sigma)=(2,2,1)\times0$, whereas $d_M(\Sat^{\m^*}\ODpi)=(3,1,1)\times0$. At the level of $G$, $\WF(\pi)$ is special, so specialness does not detect the failure.

\section{The canonical quotient criterion}\label{sec:criterion}

The results of \cite{Som01,Ach03,MMY} quoted in this section are stated for complex groups. We use them for nilpotent orbits over $\overline{\mathbb F}_q$ in good characteristic. For this, it is not enough to match orbits and abstract component groups: one must match pairs $(\cO,\bar c)$, and in particular the class of $s^*$. The following lemma reduces every pair to distinguished data.

\begin{lemma}\label{lem:dist}
Let $\bar K$ be an adjoint group over an algebraically closed field of good characteristic. Let $e\in\bar{\mathfrak k}$ be nilpotent, let $t\in Z_{\bar K}(e)$ be semisimple, and put $L:=Z_{\bar K}(t)^\circ$. Let $S$ be a maximal torus of $Z_L(e)^\circ$, and put $L_0:=Z_L(S)$.
\begin{enumerate}
\item For generic $z\in S$ we have $Z_{\bar K}(tz)^\circ=L_0$, and $tz$ has the same image as $t$ in the component group of $Z_{\bar K}(e)$.
\item $L_0$ is a Levi subgroup of $L$, and $e$ is distinguished in $L_0$.
\item The recipe of Remark~\ref{rem:sommers} gives the same orbit for $(L,L\cdot e)$ and for $(L_0,L_0\cdot e)$.
\end{enumerate}
\end{lemma}

\begin{proof}
(1) Let $T$ be a maximal torus of $L$ containing $S$. Then $t\in Z(L)\subseteq T$. The group $Z_{\bar K}(tz)^\circ$ is generated by $T$ and the root subgroups for the roots $\alpha$ with $\alpha(t)\alpha(z)=1$. If $\alpha$ is nontrivial on $S$, this fails for generic $z$. If $\alpha$ is trivial on $S$, it holds if and only if $\alpha(t)=1$, i.e.\ $\alpha$ is a root of $L$. So the roots of $Z_{\bar K}(tz)^\circ$ are the roots of $L$ that are trivial on $S$, which are the roots of $L_0$. Since $S$ is connected and centralizes $e$, the elements $t$ and $tz$ lie in the same component of $Z_{\bar K}(e)$.

(2) $L_0$ is the centralizer of a torus in $L$. The torus $S$ is central in $L_0$. A torus of $Z_{L_0}(e)$ commutes with $S$, so together with $S$ it generates a torus of $Z_L(e)^\circ$, which equals $S$ by maximality. Hence every torus of $Z_{L_0}(e)$ is central in $L_0$.

(3) Let $L_0^\vee\subseteq L^\vee$ be the dual Levi subgroup. By \eqref{eq:BV} and Theorem~\ref{thm:LS},
\[
\Spr_{L^\vee}\bigl(d_{L^\vee}(L\cdot e)\bigr)=j^{W(L)}_{W(L_0)}\Spr_{L_0^\vee}\bigl(d_{L_0^\vee}(L_0\cdot e)\bigr).
\]
Now apply $j^{W}_{W(L)}$ and use transitivity.
\end{proof}

Over $\mathbb C$, part (3) is the independence statement \cite[Prop.~7]{Som01}. By Lemma~\ref{lem:dist}, every pair $(\cO,\bar c)$ is represented by a pseudo-Levi subgroup $L_0$ and a distinguished orbit of $\mathfrak l_0$. For each simple adjoint factor, McNinch and Sommers \cite[Props.~5, 23, 35 and the discussion preceding Thm.~36]{McNS} identify the nilpotent and unipotent data and match these labels with those over $\mathbb C$, including the ambient orbit. The trivial class corresponds to the trivial class, as one sees by taking $t=1$. The recipe for $d_S$ and the number $\widetilde b$ below depend only on the label, since the Weyl groups, $j$-induction and the Springer correspondence for trivial local systems agree in good characteristic. The same holds for the closure order and for $d$.

Throughout, $\Abar(\cO)$ denotes Lusztig's canonical quotient for the corresponding complex orbit. By the image of $\bar c$ in $\Abar(\cO)$ we mean the image of the complex component class with the same distinguished label. We thus apply Proposition~\ref{prop:sommers} to the matched complex pair.

For a nilpotent orbit $\cO$ in an adjoint group $\bar K$ and a conjugacy class $\bar c$ of $A(\cO)$, put
\[
\widetilde b(\cO,\bar c):=\dim\mathcal B_u\qquad(u\in d_S(\cO,\bar c)).
\]
This is the $b$-value of the $W$-representation in Remark~\ref{rem:sommers}, and it agrees with Sommers' definition \cite[\S4, \S6]{Som01}, \cite[\S2.9]{MMY}. Lusztig's canonical quotient $\Abar(\cO)$ is defined for every nilpotent orbit, special or not \cite[\S5]{Som01}.

\begin{proposition}[Sommers \cite{Som01}, Achar \cite{Ach03}]\label{prop:sommers}
Let $\cO$ be any complex nilpotent orbit, and let $\bar c,\bar c_1,\bar c_2$ be conjugacy classes in $A(\cO)$.
\begin{enumerate}
\item $d_S(\cO,1)=d(\cO)$ \cite{Som01}, \cite[Prop.~2.12(iii)]{MMY}.
\item $d_S(\cO,\bar c_1)=d_S(\cO,\bar c_2)$ if and only if $\bar c_1$ and $\bar c_2$ have the same image in $\Abar(\cO)$ \cite[Prop.~15]{Som01}, \cite[Thms.~5.1, 6.1]{Ach03}; see \cite[Lemma~2.13]{MMY}.
\item $\widetilde b(\cO,1)\le\widetilde b(\cO,\bar c)$ \cite[Prop.~3]{Som01}. The kernel of $A(\cO)\to\Abar(\cO)$ is the union of the classes $\bar c$ for which equality holds \cite[Thm.~6]{Som01}.
\item $d_S(\cO,\bar c)\le d(\cO)$ in the closure order \cite[Prop.~2.3]{Ach03}.
\end{enumerate}
\end{proposition}

In \cite{Ach03}, part (4) is stated as $(\cO,1)\le(\cO,\bar c)$ for the partial order on pairs defined by $(\cO,\mathcal C)\le(\cO',\mathcal C')$ if and only if $\cO\le\cO'$ and $d_S(\cO,\mathcal C)\ge d_S(\cO',\mathcal C')$.

\begin{theorem}\label{thm:criterion}
Assume Hypothesis~\ref{hyp}, and let $\pi=\pm R^G_M\sigma$. Let $K\in\{G,M\}$, with $\chi=\pi$ or $\chi=\sigma$ respectively. Put $\cO_K:=\Sat^{\mathfrak k^*}_{\cc}\ODpi$, and let $\bar c_K$ be the image of the complex class corresponding to $s^*$ in $\Abar_{K^*_{\mathrm{ad}}}(\cO_K)$.
\begin{enumerate}[label=(\alph*)]
\item $\WF(\chi)\le d_K(\cO_K)$ in the closure order.
\item The following are equivalent:
\begin{enumerate}[label=(\arabic*)]
\item $\WF(\chi)=d_K(\cO_K)$;
\item $\dim\WF(\chi)=\dim d_K(\cO_K)$;
\item $a_{D_K\chi}=b_{\Spr_K(d_K(\cO_K))}$;
\item $\bar c_K=1$.
\end{enumerate}
\item The conditions of (b) hold for $K=M$ if and only if they hold for $K=G$. In particular, $\bar c_M=1$ if and only if $\bar c_G=1$.
\end{enumerate}
\end{theorem}

\begin{proof}
Identify orbits with their complex counterparts and write $A(\cO_K)$ for the complex component group. By Theorem~\ref{thm:main} and Remark~\ref{rem:sommers}, $\WF(\chi)=d_S(\cO_K,[s^*])$, where $[s^*]$ denotes the complex component class matched to the class of the image of $s^*$. So (a) is Proposition~\ref{prop:sommers}(4).

(b) By definition, $\widetilde b(\cO_K,[s^*])=\dim\mathcal B_u$ for $u\in\WF(\chi)$. By Proposition~\ref{prop:sommers}(1), $\widetilde b(\cO_K,1)=\dim\mathcal B_u$ for $u\in d_K(\cO_K)$. Recall that $\dim\mathcal B_u=\frac12(\dim\mathcal N_K-\dim\cO)$ for $u\in\cO$.

(1)$\Rightarrow$(2) is clear. (2)$\Rightarrow$(1): by (a), $\WF(\chi)$ lies in the closure of $d_K(\cO_K)$, and an orbit in the closure of another orbit of the same dimension is equal to it. (2)$\Leftrightarrow$(3) holds because $\dim\mathcal B_u=a_{D_K\chi}$ on $\WF(\chi)$, by Corollary~\ref{cor:support}. (2)$\Leftrightarrow$(4): condition (2) means $\widetilde b(\cO_K,[s^*])=\widetilde b(\cO_K,1)$, and by Proposition~\ref{prop:sommers}(3) this holds if and only if $[s^*]$ is contained in the kernel of $A(\cO_K)\to\Abar(\cO_K)$. Alternatively, (1)$\Leftrightarrow$(4) follows directly from Proposition~\ref{prop:sommers}(1) and (2).

(c) Put $\delta:=\dim\g-\dim\m$. Since $\cO_G=\Sat^{\g^*}_{\m^*}\cO_M$, equation \eqref{eq:BV} and Corollary~\ref{cor:ind} give
\[
d_G(\cO_G)=\Ind^{\g}_{\m}d_M(\cO_M),\qquad \WF(\pi)=\Ind^{\g}_{\m}\WF(\sigma).
\] By Theorem~\ref{thm:LS}, induction from $\m$ to $\g$ raises dimensions by $\delta$. Hence
\[
\dim d_G(\cO_G)-\dim\WF(\pi)=\dim d_M(\cO_M)-\dim\WF(\sigma).
\]
So condition (b)(2) holds for $K=G$ if and only if it holds for $K=M$, and (b) gives the rest.
\end{proof}

\begin{remark}[A numerical form of (c)]\label{rem:numerical}
Part (c) can also be read off from condition (b)(3). First, $D_GR^G_M=\pm R^G_MD_M$, and $\deg R^G_M\sigma=\pm[G^F:M^F]_{p'}\deg\sigma$; hence $a_{D_G\pi}=a_{D_M\sigma}$. Second, $\Spr_G(d_G(\cO_G))=j^W_{W_M}\Spr_M(d_M(\cO_M))$ by \eqref{eq:BV} and Theorem~\ref{thm:LS}, and $j$-induction preserves $b$-values.
\end{remark}

Once $\cO_K$ is known, the remaining input for (b)(3) is the $p$-part of the degree of $D_K\chi$. Although $\Ind^{\g}_{\m}$ is not injective, this does not affect the criterion: by (c), $\bar c_K$ can be tested for either $K$. By Lemma~\ref{lem:levi}(2), $s^*$ is quasi-isolated in $M^*$, so the essential case of Theorem~\ref{thm:criterion} is $K=M$. In particular, the numerical test (b)(3) can be carried out entirely in $M$.

\begin{remark}[Non-special saturations]\label{rem:nonspecial}
The orbit $\cO_K$ can be non-special (\S2.3). Theorem~\ref{thm:criterion} does not need specialness, because the statements of Proposition~\ref{prop:sommers} hold for all orbits.

For example, let $G=\SO_5$, $G^*=\Sp_4$, and let $s^*$ have eigenvalues $(\lambda,\lambda^{-1},1,1)$ with $\lambda\in\Fq^\times$, $\lambda\ne\pm1$ (so $q\ge5$). Then $C=M^*=\GL_1\times\Sp_2$ and $M=\GL_1\times\SO_3$, so we are in case (i). Let $\pi$ have $\cF(\pi)=\{\{1\}\}$. Then $\ODpi$ is regular in $\cc$, so $\cO_M$ is regular, hence special. But $\cO_G=(2,1,1)$ is not special; it lies in the special piece of $(2,2)$. By Proposition~\ref{prop:yes},
\[
\WF(\pi)=d_G(2,1,1)=d_G(2,2)=(3,1,1)=\Ind^{\mathfrak{so}_5}_{\mathfrak{gl}_1\oplus\mathfrak{so}_3}(0),
\]
and $\bar c_G=1$. In the other examples of this paper $\cO_K$ is special.
\end{remark}

\begin{remark}[Upper bound]\label{rem:upper}
Theorem~\ref{thm:criterion}(a) is a finite-field analogue of the wavefront upper bound conjecture \cite{CK25}; compare \cite{AC26}. The proof of Proposition~\ref{prop:sommers}(4) in \cite{Ach03} is by explicit formulas in classical types and by inspection of tables in exceptional types. By Proposition~\ref{prop:sommers}(3), the weaker inequality $\dim\WF(\chi)\le\dim d_K(\cO_K)$ already follows from \cite{Som01}.

Achar's inequality is only needed for $K=M$, i.e.\ for quasi-isolated $s^*$. Indeed, if $\WF(\sigma)\le d_M(\cO_M)$, then, since induction preserves the closure order (Theorem~\ref{thm:LS}), Corollary~\ref{cor:ind} and \eqref{eq:BV} give $\WF(\pi)=\Ind^{\g}_{\m}\WF(\sigma)\le\Ind^{\g}_{\m}d_M(\cO_M)=d_G(\cO_G)$.
\end{remark}

\begin{example}[Consistency check]\label{ex:consistency}
In Propositions~\ref{prop:SO5}, \ref{prop:Sp2n} ($n\ge2$) and~\ref{prop:SO7}, $\bar c_G\ne1$, and the dimensions differ ($4<6$, $2n<4n-2$, $14<16$). In each case $\WF(\pi)<d_G(\cO_G)$ in the closure order. In Proposition~\ref{prop:SO7}, also $\bar c_M\ne1$ (Remark~\ref{rem:SO5class}), as Theorem~\ref{thm:criterion}(c) requires. In Example~\ref{ex:Sp4} and Remark~\ref{rem:nonspecial}, $\bar c_G=1$, and $\WF(\pi)=d_G(\cO_G)$.
\end{example}

\begin{example}[$B_3$]\label{ex:B3}
We list $d_S$ on pairs consisting of a special orbit of $\mathfrak{sp}_6$ and a class in $\Abar$, with values in the orbits of $\mathfrak{so}_7$. By \cite[Def.~5.17, Cor.~5.19]{MMY}, the rank of $\Abar$ as an elementary abelian $2$-group is the number of distinct even parts of even height. Among these special orbits only $(4,2)$ and $(2,2,1,1)$ have such a part, namely $2$ of height two. Thus $\Abar=\mathbb Z/2$ in these two cases and is trivial otherwise.
\[
\begin{array}{ll}
(6)\mapsto(1^7), & (3,3)\mapsto(3,2,2),\\
((4,2),1)\mapsto(3,1^4), & ((4,2),\bar c)\mapsto(2,2,1^3),\\
(2,2,2)\mapsto(3,3,1), & (1^6)\mapsto(7),\\
((2,2,1,1),1)\mapsto(5,1,1), & ((2,2,1,1),\bar c)\mapsto(3,3,1).
\end{array}
\]
For $((4,2),\bar c)$, take $t$ acting by $-1$ on the block of size $2$. Then $L=\Sp_4\times\Sp_2$, and the representation $j^{W(B_3)}_{W(B_2)\times W(B_1)}(\sgn)$ has $b=5$. For $((2,2,1,1),\bar c)$, see Proposition~\ref{prop:SO7}. For each nontrivial class the dimension drops ($10\to8$ and $16\to14$), and the value lies in the closure of $d(\cO)$, as Theorem~\ref{thm:criterion} requires.

Every orbit of $\mathfrak{so}_7$ occurs, in accordance with the surjectivity of $d_S$ \cite[Prop.~13]{Som01}. But $d_S$ is not injective on such pairs: there are eight pairs and seven orbits. Moreover, $d_S((2,2,1,1),\bar c)$ does not lie in the special piece $\{(5,1,1)\}$ of $d((2,2,1,1))$.
\end{example}

\section{Endoscopic $j$-induction and the unipotent correspondent}

\subsection{Endoscopic $j$-induction}

\begin{lemma}\label{lem:J}
Let $K\in\{G,M\}$, and let $E$ be an $F$-stable special representation of $W_s$. There is a unique nilpotent orbit $J^K_s(E)\subseteq\mathfrak k$ with $\Spr_K(J^K_s(E))=j^{W(K)}_{W_s}(E)$.
\end{lemma}

\begin{proof}
See \cite[13.3]{L84} and \cite{L09}. Alternatively, under Hypothesis~\ref{hyp}, argue as follows. The family of $E$ is $F$-stable, so it is the family of a unipotent character of $\tC^{F^*}$ \cite[4.23]{L84}. Jordan decomposition then gives $\tchi\in\cE(\tK^F,\ts)$ with $E(\tchi)=E$. Now apply Theorem~\ref{thm:L92}.
\end{proof}

\begin{definition}\label{def:J}
For an $F$-stable special orbit $\cO\subseteq\h_s$, the \emph{endoscopic $j$-induction} of $\cO$ to $K$ is
\[
J^K_s(\cO):=J^K_s(\Spr_{H_s}(\cO)).
\]
\end{definition}

By Lemma~\ref{lem:twist}, $J^K_s$ is invariant under $A(s^*)^{F^*}$. If $C^\circ$ is a Levi subgroup of $G^*$, then $J^K_s=\Ind^{\mathfrak k}_{\h_s}$. In general, $J^G_s=\Ind^{\g}_{\m}\circ J^M_s$ by transitivity.

\subsection{The unipotent correspondent}
The groups $C^\circ$ and $H_s$ have the same Weyl group $W_s$, with mutually inverse Frobenius actions under the duality identification \cite[\S14.7]{Tay16}. So the $F$-stable families of $W_s$ index families of unipotent characters of both $C^{\circ F^*}$ and $H_s^F$ \cite[4.23]{L84}.

\begin{definition}\label{def:unipcorr}
A \emph{unipotent endoscopic correspondent} of $\pi$ is any $\tau\in\Uch(H_s^F)$ whose family lies in $\cF(\pi)$.
\end{definition}

For a correspondent $\tau$ let $\mathbf F\in\cF(\pi)$ be its family and $E$ its special member. Write $\cO^\vee_\pi(\mathbf F)$ and $\ODpi(\mathbf F)$ for the representatives in Lemma~\ref{lem:param}(1),(2), with Springer representations $\widehat E$ and $E$, respectively. Applying Definition~\ref{def:param} to $H_s$, with semisimple element $1$ and dual group $C^\circ$, gives
\begin{equation}\label{eq:param}
\cO^\vee_\tau=\cO^\vee_\pi(\mathbf F),\qquad \cO^\vee_{D\tau}=\ODpi(\mathbf F).
\end{equation}

\begin{theorem}\label{thm:unip}
Assume Hypothesis~\ref{hyp}, and assume Theorems~\ref{thm:L92} and~\ref{thm:KL} for a regular embedding $H_s\hookrightarrow\widetilde H_s$. (The prime $p$ is good for $C^\circ$ by \cite[Prop.~16]{McNS}, hence also for $H_s$ by duality.) Let $\tau$ be a unipotent endoscopic correspondent of $\pi$ with family $\mathbf F$. Then:
\begin{enumerate}
\item $\WF(\tau)=d_{H_s}(\cO^\vee_{D\tau})=d_{H_s}(\ODpi(\mathbf F))$;
\item $J^M_s(\WF(\tau))=\WF(\sigma)$;
\item $J^G_s(\WF(\tau))=\WF(\pi)=\Ind^{\g}_{\m}\WF(\sigma)$;
\item $J^M_s(\WF(\tau))\le d_M(\Sat^{\m^*}_{\cc}\ODpi)$, with equality if and only if $\bar c_M=1$, equivalently $\bar c_G=1$.
\end{enumerate}
\end{theorem}

\begin{proof}
(1) Let $E$ be the special member of $\mathbf F$. Apply Corollary~\ref{cor:support} to $H_s$ with semisimple element $1$, so that the $j$-induction is the identity. This gives $\Spr_{H_s}(\WF(\tau))=\widehat E=\Spr_{H_s}(d_{H_s}(\ODpi(\mathbf F)))$. Parts (2) and (3) are Theorem~\ref{thm:main} and Corollary~\ref{cor:ind}, and (4) follows from (2) and Theorem~\ref{thm:criterion}.
\end{proof}

Theorem~\ref{thm:unip} is a reformulation, of the same status as Theorem~\ref{thm:main}, that separates two steps: duality inside $H_s$ (part (1), the classical case of a unipotent character), followed by $J_s$. Part (4) says that the second step is compatible with Lusztig--Spaltenstein duality exactly when $\bar c_M=1$. Thus the answer to Question~\ref{q:main} is yes inside $H_s$. It is yes for $M$ when $C^\circ$ is a Levi subgroup, since then $J^M_s=\Ind^{\m}_{\h_s}$ (Proposition~\ref{prop:yes}). In general it is governed by Theorem~\ref{thm:criterion}.

\subsection{Classical groups}
Assume $q$ is odd and let $G\in\{\SO_{2n+1},\Sp_{2n},\SO^\pm_{2n}\}$. Let $I(V)$ denote the full isometry group of the symplectic or quadratic space $V$, and put $G^*=I(V)^\natural$. Here $(\cdot)^\natural$ is the identity in the symplectic case and denotes the elements of determinant $1$ in the quadratic case. Decompose
\[
V=V_1\oplus V_{-1}\oplus\bigoplus_{\{\lambda,\lambda^{-1}\}}(V_\lambda\oplus V_{\lambda^{-1}}),
\]
where we take one $\lambda$ from each inverse pair with $\lambda\ne\pm1$ in all sums and products, and put $m_\lambda=\dim V_\lambda$. We use $W(D_0)=W(D_1)=1$ and $D_2=A_1\times A_1$.

\begin{table}[ht]
\centering
\resizebox{\textwidth}{!}{%
\begin{tabular}{@{}llll@{}}
\toprule
$G$ & $\SO_{2n+1}$ & $\Sp_{2n}$ & $\SO_{2n}$\\
\midrule
$(\dim V_1,\dim V_{-1})$ & $(2a,2b)$ & $(2a+1,2b)$ & $(2a,2b)$\\
$C^\circ$ (mod $\prod\GL$) & $\Sp_{2a}\times\Sp_{2b}$ & $\SO_{2a+1}\times\SO_{2b}$ & $\SO_{2a}\times\SO_{2b}$\\
$A(s^*)$ & $1$ & $\mathbb Z/2$ iff $b\ge1$ & $\mathbb Z/2$ iff $ab\ne0$\\
$M$ (mod $\prod\GL_{m_\lambda}$) & $\SO_{2n_0+1}$ & $\Sp_{2n_0}$ & $\SO_{2n_0}$\\
$H_s$ (mod $\prod\GL_{m_\lambda}$) & $\SO_{2a+1}\times\SO_{2b+1}$ & $\Sp_{2a}\times\SO_{2b}$ & $\SO_{2a}\times\SO_{2b}$\\
$W_s\subseteq W_M$ & $W(B_a)\times W(B_b)\subseteq W(B_{n_0})$ & $W(C_a)\times W(D_b)\subseteq W(C_{n_0})$ & $W(D_a)\times W(D_b)\subseteq W(D_{n_0})$\\
$C=M^*$ iff & $ab=0$ & $b=0$ & $ab=0$\\
$C^\circ$ Levi iff & $ab=0$ & $b\le1$ & $\min(a,b)\le1$\\
\bottomrule
\end{tabular}}
\caption{Types $B$, $C$, $D$; here $n_0=a+b$. The Weyl group row suppresses the common factor $\prod_{\{\lambda,\lambda^{-1}\}} S_{m_{\lambda}}$, $\lambda\neq \pm 1$ on both sides.}
\label{tab:classical}
\end{table}

\begin{lemma}\label{lem:classical}\leavevmode
\begin{enumerate}[beginpenalty=10000]
\item For $\GL_n$ and $\mathrm U_n$, $C=M^*$. For $\mathrm{SL}_n$ and $\mathrm{SU}_n$, $C^\circ$ is a Levi subgroup of $G^*$.
\item For $G$ of type $B$, $C$ or $D$ as above,
\[
C=\Bigl(I(V_1)\times I(V_{-1})\Bigr)^\natural\times\prod_\lambda\GL(V_\lambda),\qquad M^*=I(V_1\oplus V_{-1})^\natural\times\prod_\lambda\GL(V_\lambda),
\]
and the remaining data are as in Table~\ref{tab:classical}. The $\GL$ factors and the even orthogonal factors carry the forms induced by Frobenius, which may permute the $\GL$ factors.
\end{enumerate}
\end{lemma}

\begin{proof}
(1) For $\mathrm{SL}_n$, $C^\circ$ is the image of the centralizer in $\GL_n$ of a lift of $s^*$, which is a Levi subgroup. The case of $\mathrm{SU}_n$ is similar.

(2) The eigenspaces $V_\lambda$ and $V_\mu$ are orthogonal unless $\lambda\mu=1$. Hence the centralizer of $s^*$ in $I(V)$ is $I(V_1)\times I(V_{-1})\times\prod\GL(V_\lambda)$, and intersecting with $G^*$ gives $C$. Suppose $V_1\ne0\ne V_{-1}$. In the quadratic case, an element of determinant $-1$ on both factors inverts every central torus of $\SO(V_{\pm1})$. Hence $Z(C)^\circ=\prod_\lambda\GL_1$, acting by $t^{\pm1}$ on $V_{\lambda^{\pm1}}$, and $M^*=C_{G^*}(Z(C)^\circ)$ is as stated. If one of $V_{\pm1}$ is zero, then $C$ is a Levi subgroup.

Next, $I(V_1)^\circ\times I(V_{-1})^\circ$ is a Levi subgroup of $I(V_1\oplus V_{-1})^\circ$ if and only if it is the centralizer of its central torus. This happens if and only if one of $V_{\pm1}$ is zero, or, in the quadratic case, one of $V_{\pm1}$ is a plane, so that the corresponding factor $\SO_2$ is a torus. A trivial factor is not enough. For instance, if $\dim V_1=1$ and $\dim V_{-1}=2n$ with $n\ge2$, then $I(V_1)^\circ=1$, but $\SO_{2n}$ is not a Levi subgroup of $\SO_{2n+1}$ (Proposition~\ref{prop:Sp2n}). This gives the last row of Table~\ref{tab:classical}. Finally, the duals are read off from $\Sp_{2m}\leftrightarrow\SO_{2m+1}$, $\SO_{2m}\leftrightarrow\SO_{2m}$ and $\GL_m\leftrightarrow\GL_m$.
\end{proof}

For $\Sp_{2n}$ with $b\ge1$, the nontrivial element of $A(s^*)$ acts on the $\SO_{2b}$ factor by conjugation by an isometry of determinant $-1$. For $\SO_{2n}$ with $ab\ne0$, it acts this way on both factors simultaneously. This induces the graph automorphism on each $D_r$ with $r\ge2$, and inversion on $\SO_2$, trivial on its Weyl group. Families are permuted accordingly, and $J_s$ is invariant under this action (Lemma~\ref{lem:twist}).

\begin{example}\label{ex:Js}\leavevmode
\begin{enumerate}
\item In Proposition~\ref{prop:SO5}: $H_s=\SO_3\times\SO_3$, $\tau=1$, $\WF(\tau)=0=d_{H_s}(\Oreg)$ and $J^G_s(0)=(2,2,1)$.
\item In Proposition~\ref{prop:Sp2n}: $H_s=\SO^\kappa_{2n}$, $\tau=1$, $\WF(\tau)=0$ and $J^G_s(0)=(2,1^{2n-2})$.
\item In Proposition~\ref{prop:SO7}: $J^M_s(0)=(2,2,1)\times0$ and $J^G_s(0)=(3,3,1)$.
\end{enumerate}
\end{example}

\begin{remark}[Waldspurger]\label{rem:wal}
Waldspurger studies the endoscopic transfer of nilpotent orbital integrals for unramified classical groups \cite{Wal01}. He also computes wavefront sets of unipotent representations of $p$-adic $\SO(2n+1)$ by an endoscopic induction of partitions \cite{Wal18}. For the special partitions treated in \cite[Lemma~3.4, Remark~3.6]{AC26}, his map agrees with $J_s$ at the level of partitions. This comparison does not distinguish the two orbits of a very even partition. The groups $\SO_{2a+1}\times\SO_{2b+1}$, $\Sp_{2a}\times\SO^\kappa_{2b}$ and $\SO^{\kappa_1}_{2a}\times\SO^{\kappa_2}_{2b}$ in Table~\ref{tab:classical} are unramified endoscopic groups. Relative to the corresponding classical factors of $M$ of rank $n_0$, they are elliptic unless a split $\SO_2$ factor occurs only on the endoscopic side.
\end{remark}

\section{Further remarks}

\begin{remark}[Fibres]\label{rem:fibres}
For fixed $s^*$, the nilpotent parameter and the geometric wavefront sets depend only on $\cF(\pi)$. When $Z(G)$ is disconnected, several $\pi\in\cE(G^F,s^*)$ can share the same $\cF(\pi)$ \cite{L88}. An example is the pair of Weil characters of the same degree $(q^n+\kappa)/2$ in Proposition~\ref{prop:Sp2n}(1) (Remark~\ref{rem:weil}). Distinguishing them requires rational information, such as multiplicities in the individual generalized Gelfand--Graev representations $\Gamma_u$, $u\in\WF(\pi)^F$. In the Weil example, $\WF(\pi)^F=(2,1^{2n-2})^F$ consists of two $G^F$-orbits, indexed by the square classes of $\Fq^\times$. Proposition~\ref{prop:weilGGGR} below shows that the two Weil characters of the same degree are separated by these two orbits. This reflects the choice of additive character in the Weil representation.
\end{remark}

\begin{remark}[Finer invariants]\label{rem:finer}
Achar's duality~$d_A$ \cite{Ach03} attaches to~$(\cO_K,\bar c_K)$ a pair whose first coordinate is~$\WF(\chi)$ by Theorem~\ref{thm:main}. The second coordinate is a conjugacy class in the canonical quotient of this orbit. This is the finite-field shadow formal of the canonical unramified wavefront set in~\cite{CMO-I,CMO-II}. For fixed~$s^*$ the pair still depends only on~$\cF(\pi)$. Distinguishing such characters requires additional information, for instance the multiplicities of the rational generalized Gelfand--Graev representations attached to the geometric wavefront orbit, as in Proposition~\ref{prop:weilGGGR}.
\end{remark}

\subsection{Rational generalized Gelfand--Graev representations and the Weil characters}
Let $q$ be odd and $G=\Sp_{2n}$. Fix a nontrivial additive character $\psi$ of $\Fq$, and put $\psi_a(t)=\psi(at)$ for $a\in\Fq^\times$. Let $\omega_a$ be the Weil representation of $G^F$ attached to $\psi_a$, realized on the functions on $\Fq^n$ (the Schr\"odinger model \cite{Ger77}), and let $\omega_a^+$, $\omega_a^-$ be its subrepresentations on even and odd functions. They are irreducible, of degrees $(q^n+1)/2$ and $(q^n-1)/2$. The representation $\omega_a$ depends only on the square class of $a$. So, for a nonsquare $\nu\in\Fq^\times$, the Weil characters of a given degree are $\omega_a^\pm$ and $\omega_{\nu a}^\pm$.

Let $U$ be the unipotent radical of the stabilizer in $G^F$ of an isotropic line. For $n\ge2$ it is a Heisenberg group of order $q^{2n-1}$, whose centre $Z=\{z(t):t\in\Fq\}$ is a long-root subgroup; for $n=1$, $U=Z$. For $b\in\Fq^\times$, let $\eta_b$ be the unique irreducible representation of $U$ on which $Z$ acts by $\psi_b$; it has degree $q^{n-1}$. Put
\[
\Gamma_b:=\Ind_U^{G^F}\eta_b.
\]
These are the generalized Gelfand--Graev representations attached to the elements of the minimal orbit $(2,1^{2n-2})$ \cite{Kaw87}, \cite[\S5]{Tay16}: here $U$ is the subgroup attached to the positive part of the Dynkin grading, and $\eta_b$ is induced from an extension of $\psi_b$ to the inverse image in $U$ of a Lagrangian subspace of $U/Z$. The representation $\Gamma_b$ depends only on the square class of $b$, and the two square classes correspond to the two $G^F$-orbits in $(2,1^{2n-2})^F$.

\begin{proposition}\label{prop:weilGGGR}
With a suitable choice of the coordinate $t$ on $Z$, for all $a,b\in\Fq^\times$ and both signs,
\[
\bigl\langle\Gamma_b,\omega_a^\pm\bigr\rangle_{G^F}=
\begin{cases}
1,&\text{if $2b/a$ is a square in $\Fq^\times$,}\\
0,&\text{otherwise.}
\end{cases}
\]
In particular, each irreducible Weil character occurs in exactly one of the two rational generalized Gelfand--Graev representations of the minimal orbit, with multiplicity one, and the two Weil characters of the same degree occur in different ones.
\end{proposition}

\begin{proof}
In the Schr\"odinger model, $Z$ is contained in the unipotent radical of the Siegel parabolic subgroup, which acts by multiplication by quadratic characters. With a suitable coordinate $t$,
\[
\bigl(\omega_a(z(t))f\bigr)(x)=\psi\Bigl(\frac{a\,t\,x_1^2}{2}\Bigr)f(x),\qquad x=(x_1,\dots,x_n)\in\Fq^n.
\]
So the $\psi_b$-eigenspace of $Z$ in $\omega_a$ consists of the functions supported on $\{x:x_1^2=2b/a\}$. It is zero if $2b/a$ is not a square. Otherwise $x_1$ takes two nonzero values $\pm c$, and $x\mapsto-x$ exchanges the two sets $\{x_1=c\}$ and $\{x_1=-c\}$, each of which has $q^{n-1}$ points. Hence the even functions and the odd functions in this eigenspace each form a space of dimension $q^{n-1}$. Since $Z$ is central in $U$, this space is stable under $U$, and $U$ acts on it by a multiple of $\eta_b$. As $\dim\eta_b=q^{n-1}$, it is one copy of $\eta_b$. So $\langle\eta_b,\omega_a^\pm|_U\rangle$ is $1$ or $0$ according to whether $2b/a$ is a square, and the formula follows by Frobenius reciprocity. The last statement follows by replacing $a$ by $\nu a$.
\end{proof}

A different choice of coordinate or of pairing in the construction of $\Gamma_b$ can exchange the names of the two square classes, but it does not affect the last statement of Proposition~\ref{prop:weilGGGR}. For $n=1$ the proposition recovers the fact that each of the four characters of $\mathrm{SL}_2(q)$ of degree $(q\pm1)/2$ occurs in exactly one of the two Gelfand--Graev representations.

\subsection{The $p$-adic analogue}\label{ss:padic}
Consider an inner-to-split connected reductive group over a nonarchimedean local field of characteristic zero and sufficiently large residue characteristic. Let $X$ be an irreducible representation with unipotent cuspidal support and write $\cO^\vee_{AZ(X)}$ for the nilpotent orbit in the parameter of its Aubert--Zelevinsky dual.  For real infinitesimal character, the canonical unramified and algebraic wavefront sets satisfy
\begin{equation*}
 \WF_{\mathrm{can}}(X)=d_A(\cO^\vee_{AZ(X)},1)\,,\qquad
 \WF_{\mathrm{alg}}(X)=d(\cO^\vee_{AZ(X)})
\end{equation*}
by~\cite[Thm.~1.4.1(1)]{CMO-II}, building on~\cite{CMO-I}. For supercuspidal~$X$ the normalized Aubert involution fixes~$X$ \cite{Aub95}. See~\cite[Thm.~5.0.2]{CMO-sc} for the wavefront sets in the unipotent supercuspidal case.

Over~$\Fq$, Theorem~\ref{thm:main} computes the wavefront orbit by applying Sommers' duality to the geometric (dual) orbit and the class of~$s^*$. One might therefore ask whether, in the setting of $p$-adic groups, and for arbitrary infinitesimal character, there is a conjugacy class~$\bar c$ in~$\Abar(\cO^\vee_{AZ(X)})$ such that
\begin{equation*}
 \WF_{\mathrm{alg}}(X)=d_S(\cO^\vee_{AZ(X)},\bar c)\,.
\end{equation*}
The $E_7$ example of~\cite[Ex.~1.4.2]{CMO-II} shows that this can fail. There
\begin{equation*}
 \cO^\vee_{AZ(X)}=A_3+A_2+A_1\,,\qquad
 \WF_{\mathrm{alg}}(X)=A_4+A_1 < A_4+A_2=d(\cO^\vee_{AZ(X)})\,.
\end{equation*}
Since~$\Abar(A_3+A_2+A_1)$ is trivial \cite[\S9]{Som01}, the only possible choice is~$\bar c=1$, which gives~$A_4+A_2$.

Okada's conjecture~\cite[Conj.~1.4.3]{CMO-II} proposes the opposite duality direction for the wavefront set. For every irreducible unipotent representation~$X$, it predicts that the canonical unramified wavefront set consists of a single pair~$(\cO,\bar a)$ satisfying
\begin{equation*}
 d_S(\cO,\bar a)=\cO^\vee_{AZ(X)}\,.
\end{equation*}
In the $E_7$ example above, this works: the nonidentity class in $\Abar(A_4+A_1)$ has precisely this property \cite[\S9, type $E_7$]{Som01}.

\smallskip

Notice that the analogue of Okada's conjecture for {\it arbitrary} Lusztig series over $\Fq$ fails in the $\SO_7$ example of Proposition \ref{prop:SO7}, since the wavefront orbit $(3,3,1)$ has trivial canonical quotient and $d_S((3,3,1),1)=(2,2,2)\ne(2,2,1,1)=\cO_G$ \cite[Prop.~5.16, Def.~5.17 and Cor.~5.19]{MMY}.

\ 

\noindent
{\it Acknowledgements.} The second author would like to thank Prof. George Lusztig for many helpful conversations about his ``orange book'' and unipotent supports, and Oxford University for their hospitality during her visit in summer 2025.

\ 

\noindent
{\it AI disclosure.} We used Claude Opus 5.5 to polish and check the correctness of the contents, to search for references and for computations in examples and ChatGPT Astra 6.3 for the final revision.

\end{document}